\documentclass[11pt,a4paper]{article}
\usepackage[margin=3cm,footskip=30pt]{geometry}
\usepackage[T1]{fontenc}
\usepackage{lmodern}
\usepackage{amsmath,amsthm,amssymb,mathtools}
\usepackage{microtype}
\usepackage{indentfirst,enumitem,needspace,etoolbox}
\usepackage{tikz}
\usepackage{hyperref}
\usepackage{bookmark}
\usepackage[all]{hypcap}
\hypersetup{
  colorlinks=true,linkcolor=blue,citecolor=red,urlcolor=blue,
  bookmarksnumbered=true
}

\makeatletter
\renewcommand{\section}{\@startsection{section}{1}{\z@}%
  {2.46ex plus .6ex minus .2ex}{1.2ex plus .2ex}%
  {\normalfont\large\bfseries\centering}}
\renewcommand{\subsection}{\@startsection{subsection}{2}{\z@}%
  {2ex plus .5ex minus .2ex}{.8ex plus .2ex}%
  {\normalfont\normalsize\bfseries}}
\makeatother
\renewenvironment{abstract}{%
  \vspace{-6pt}%
  \begin{center}\normalfont\bfseries\abstractname\vspace{-5pt}\end{center}%
  \begin{list}{}{%
    \setlength{\leftmargin}{36pt}\setlength{\rightmargin}{36pt}%
    \setlength{\listparindent}{1.5em}\setlength{\itemindent}{1.5em}%
    \setlength{\parsep}{0pt}\setlength{\topsep}{0pt}}%
  \item\relax\normalfont
}{\end{list}\vspace{3.2pt}}
\newcommand{\keywords}[1]{\par\smallskip\noindent\textbf{Keywords.} #1\par}
\newcommand{\msc}[1]{\par\noindent\textbf{Mathematics Subject Classification.} #1\par}

\theoremstyle{plain}
\newtheorem{theorem}{Theorem}[section]
\newtheorem{lemma}[theorem]{Lemma}
\newtheorem{proposition}[theorem]{Proposition}
\newtheorem{observation}[theorem]{Observation}

\newtheorem{conjecture}[theorem]{Conjecture}

\theoremstyle{definition}

\newtheorem{example}[theorem]{Example}

\theoremstyle{remark}

\newenvironment{theoremproof}[1]
  {\begin{proof}[\textbf{Proof of Theorem~\ref{#1}}]}{\end{proof}}

\setlist[enumerate,1]{wide=17pt,nosep,label=(\roman*),ref=\roman*,
  font=\normalfont,labelsep=.333em}
\newcommand{\partref}[1]{\textup{(\ref{#1})}}
\newcounter{condition}
\renewcommand{\thecondition}{\roman{condition}}

\newcommand{\conditem}[1]{\refstepcounter{condition}\item[(\thecondition)]\label{#1}}
\newcounter{acondition}
\renewcommand{\theacondition}{\alph{acondition}}

\newcommand{\aconditem}[1]{\refstepcounter{acondition}\item[(\theacondition)]\label{#1}}
\apptocmd{\thebibliography}{%
  \setlength{\itemsep}{1pt plus .5pt minus .7pt}%
  \setlength{\parsep}{0pt}\setlength{\parskip}{0pt}}{}{}

\usetikzlibrary{arrows.meta}
\newcommand{\papertitle}{Minimum strong spanning subdigraphs in semicomplete split digraphs}
\hypersetup{pdftitle={\papertitle},pdfauthor={},pdfsubject={A path-cycle factor formula and a polynomial algorithm}}

\begin{document}

\title{Minimum strong spanning subdigraphs \\ in semicomplete split digraphs}
\author{}
\date{}
\author{Ke Zhao\thanks{Corresponding author: zk01gt@163.com}  \quad	 \\\small{School of Mathematics and Statistics, Ningxia University, Yinchuan, 750021, China}\\ }

\maketitle

\begin{abstract}
Bang-Jensen and Yeo conjectured that the minimum strong spanning subdigraph problem, which is NP-hard for general digraphs, is polynomially solvable for semicomplete multipartite digraphs. We confirm the conjecture for semicomplete split digraphs and characterize the optimum. Let $D$ be a strong semicomplete split digraph of order $n\ge2$ with independent set $I$ and semicomplete part $H$. The minimum number of arcs in a strong spanning subdigraph of $D$ is $n+p$, where $p$ is the minimum number of paths in a path-cycle factor $M$ such that all vertices of $I$ lie in one strong component after adding all arcs of $D$ between $I$ and $H$ to $M$. A factor attaining this minimum and a minimum strong spanning subdigraph can be found in $O(n^{18})$ time.
\msc{05C20, 05C38, 05C70, 05C85.}
\end{abstract}

\section{Introduction}\label{sec:main}

The \textbf{minimum strong spanning subdigraph (MSSS) problem}, a natural generalization of the Hamilton cycle problem, asks for a strong spanning subdigraph with as few arcs as possible. For a strong digraph $D$ of order $n\ge2$, let $\boldsymbol{\sigma(D)}$ denote the minimum number of arcs in a strong spanning subdigraph of $D$. Since every vertex in a strong digraph of order at least two has out-degree at least one, $\sigma(D)\ge n$ with equality if and only if $D$ has a Hamilton cycle. In particular, the problem is NP-hard for general digraphs (see~\cite[Section~12.2]{BG}).

The MSSS problem is the restriction of the minimum equivalent digraph problem to strong digraphs. Approximation algorithms were studied in~\cite{KRY95,KRY96,Vetta,BDK}. Hajiaghayi and Yun~\cite[Theorem~1.1]{HY} report a $(3/2-2^{-300})$-approximation in a preprint. Khuller, Raghavachari and Young~\cite{KRY96} gave an exact polynomial algorithm when no directed cycle has length greater than three. Bang-Jensen and Yeo~\cite{BY08} proved fixed-parameter tractability for the decision problem $\sigma(D)\le 2n-2-k$, with parameter $k$.

For a non-Hamiltonian strong digraph $D$, the sum of $n$ and the minimum number of paths in a path factor of $D$ is a lower bound on $\sigma(D)$~\cite[Lemma~12.1]{BJ}. Bang-Jensen and Yeo~\cite{BY} proved equality and gave polynomial algorithms for extended semicomplete and semicomplete bipartite digraphs. Bang-Jensen, Huang and Yeo~\cite{BHY} proved the analogous result for quasi-transitive digraphs (see also~\cite[Theorem~12.2.6]{BG}) and extended the algorithm to compositions of strong semicomplete digraphs of order at least two with digraphs for which a minimum path cover can be found in polynomial time. Sun and Jin~\cite[Theorem~5.8]{SJ} proved the same equality for non-Hamiltonian strong semicomplete compositions.

A digraph is \textbf{semicomplete} if every two distinct vertices are adjacent. A digraph is \textbf{semicomplete multipartite} if the vertex set can be partitioned into independent sets such that every two vertices in distinct sets are adjacent. Extended semicomplete digraphs and semicomplete bipartite digraphs are subclasses of semicomplete multipartite digraphs. Bang-Jensen, Gutin and Yeo~\cite{BGY} established the polynomial solvability of the Hamilton cycle problem for semicomplete multipartite digraphs. This result led Bang-Jensen and Yeo~\cite{BY} to propose the following conjecture (see also~\cite[Conjecture~25]{BJ}).

\begin{conjecture}\label{conj:msss}
There is a polynomial algorithm for finding a minimum strong spanning subdigraph of a strong semicomplete multipartite digraph.
\end{conjecture}

A \textbf{semicomplete split digraph} $D$ has a partition $V(D)=I\dot\cup H$ such that $I$ is independent, $D[H]$ is semicomplete and every vertex of $I$ is adjacent to every vertex of $H$. Thus every semicomplete split digraph is a semicomplete multipartite digraph with at most one partite set of order at least two. The vertices of $I$ need not have identical in- and out-neighbourhoods in $H$, as they would if $I$ were a single module in a composition.

For related problems, Bang-Jensen, Wang and Yeo~\cite{BWY} studied Hamilton paths and cycles using as few arcs as possible within the partite sets after completing a semicomplete multipartite digraph to a semicomplete digraph. Every $3$-arc-strong split digraph has a strong arc decomposition which can be found in polynomial time~\cite{BW}, and every $2$-arc-strong semicomplete split digraph has arc-disjoint in- and out-branchings with prescribed roots~\cite{AHLS}. For $k$-strong split digraphs of minimum semi-degree at least $26k+15$, Zhou, Bang-Jensen and Yan~\cite[Theorem~1.1]{ZBY} report an upper bound on the minimum number of arcs in a spanning $k$-strong oriented subdigraph.

We confirm Conjecture~\ref{conj:msss} for semicomplete split digraphs. In addition, we characterize $\sigma(D)$ in terms of an appropriately chosen path-cycle factor. Let $\boldsymbol{S}$ be the spanning subdigraph of $D$ consisting of all arcs between $I$ and $H$. For $F\subseteq A(D)$, identify $F$ with the digraph $(V(D),F)$, and write $\boldsymbol{S+F}$ for the union of $S$ and $F$. An arc set $F$ is \textbf{admissible} if one strong component of $S+F$ contains all vertices of $I$; every arc set is admissible when $|I|\le1$.

A \textbf{path-cycle factor} $M$ of $D$ is a spanning subdigraph consisting of vertex-disjoint paths and cycles, and $\boldsymbol{p(M)}$ denotes the number of paths in $M$, where a vertex of $M$ incident with no arc is regarded as a path of order one. A \textbf{cover} of $D$ is a spanning subdigraph in which every vertex has positive in-degree and out-degree. Set
$\boldsymbol{\rho(D)}=\min\{p(M):M\text{ is an admissible path-cycle factor of }D\}$ and
$\boldsymbol{\tau(D)}=\min\{|F|:F\text{ is an admissible cover of }D\}$.

Our main result is the following.
\begin{theorem}\label{main}
Let $D$ be a strong semicomplete split digraph of order $n\ge2$. Then
\begin{equation}\label{eq:main}
                    \sigma(D)=\tau(D)=n+\rho(D).
\end{equation}
One can find in $O(n^{18})$ time a minimum strong spanning subdigraph,
an admissible cover with $\tau(D)$ arcs and an admissible path-cycle
factor with $\rho(D)$ paths.
\end{theorem}

Section~\ref{sec:prelim} collects known results. Section~\ref{sec:proof} proves Theorem~\ref{main} using cycle exchanges and matchings. Section~\ref{sec:remarks} illustrates the necessity of admissibility.

\section{Terminology and preliminaries}\label{sec:prelim}

Notation and terminology not defined here follow Bang-Jensen and Gutin~\cite{BG}. All digraphs are finite and have no loops or parallel arcs, but may contain oppositely directed arcs. All paths and cycles are directed, and the length of a path or cycle is the number of arcs. For a spanning subdigraph $F$ of $D$, we use $\boldsymbol{|F|}$ to denote $|A(F)|$ when there is no ambiguity. For a vertex $v$ on a cycle $C$, let $\boldsymbol{v_C^+}$ and $\boldsymbol{v_C^-}$ denote the successor and predecessor of $v$ on $C$, respectively. We omit the subscript $C$ when the cycle is clear. For disjoint vertex sets $X,Y$ of $D$, $\boldsymbol{X\to Y}$ means $xy\in A(D)$ for every $x\in X$ and $y\in Y$. For vertex sets $X,Y$ (not necessarily disjoint), $\boldsymbol{X\nrightarrow Y}$ means that no arc of $D$ has tail in $X$ and head in $Y$. For each positive integer $d$, write $\boldsymbol{[d]}=\{1,\ldots,d\}$. For $p\le r$, $[p,r]=\{p,p+1,\ldots,r\}$.

The following form of K\H{o}nig's theorem is used in the matching argument.
\begin{theorem}\label{thm:konig}
\cite[Theorem~4.11.2]{BG}. Let $G$ be a bipartite graph and let $\nu(G)$ denote the maximum size of a matching in $G$. Then $G$ has an independent set of order $|V(G)|-\nu(G)$ and no larger independent set.
\end{theorem}

The following two results are used to order and join cycles in semicomplete multipartite digraphs.

\begin{theorem}\label{thm:hc}
\cite{BGY} (see also~\cite[Theorem 6.6.9]{BG}). There is an $O(n^7)$ time algorithm for finding a Hamilton cycle in a semicomplete multipartite digraph of order $n$ or deciding that no such cycle exists.
\end{theorem}

We use the following consequence of Yeo's irreducible cycle subdigraph theorem.
\begin{theorem}\label{thm:yeo}
\cite{Yeo} (see also~\cite[Theorem 6.6.20(a),(b)]{BG}). Let $D$ be a semicomplete multipartite digraph and let $C_1\cup\cdots\cup C_t$ be a cycle factor of $D$ with the minimum number of cycles. The cycles can be indexed so that for every arc $uv\in A(D)$ with $u\in V(C_j)$, $v\in V(C_i)$ and $1\le i<j\le t$, the vertices $u_{C_j}^+$ and $v_{C_i}^-$ belong to the same partite set of $D$.
\end{theorem}

\section{Proof of Theorem~\ref{main}}\label{sec:proof}

\subsection{Proof sketch}

Admissibility reduces to the existence of an $(s,t)$-path for specified $s,t\in I$. The arcs within $H$ of such a path form a matching in an auxiliary bipartite graph, yielding $\tau(D)=n+\rho(D)$ by~\eqref{eq:matchingfinal}. Proposition~\ref{prop:outside} converts any admissible cover into a strong spanning subdigraph without increasing the number of arcs. Lemma~\ref{op:sound} reduces the selection of prescribed arcs to tests on pairs of layers and on at most five consecutive arcs. Theorem~\ref{op:result} finds an optimal sequence in polynomial time.

\subsection{Auxiliary lemmas}

\medskip
\noindent\textbf{Admissibility and the order of the layers.}

Let $a=|I|$ and $b=|H|$. If $a\le1$, then $D$ is semicomplete and
has a Hamilton cycle~\cite[Theorem~1.5.3]{BG}. Theorem~\ref{thm:hc} finds one in $O(n^7)$ time. This cycle
attains all three minima. Henceforth $a\ge2$. Since $a\ge2$, the independent set $I$ consists precisely of the vertices having a non-neighbour in $D$.

The next aim is to find an order of the strong components of $S$ which describes reachability between the vertices of $D$. Fix a topological order of the strong components of $S$. Every strong component of order at least two meets both $I$ and $H$ since $S$ is bipartite. Each such component forms a \textbf{mixed layer}. Combine each maximal consecutive sequence of one-vertex components whose vertices all belong to $I$ or all belong to $H$ into a \textbf{pure layer}. Index the resulting layers by $1,\ldots,m$ in the given order. Let $I_i,H_i$ be the intersections of layer
$i$ with $I,H$, respectively. Write $\boldsymbol{\lambda(v)}$ for the index of
the layer containing $v$.

Write $\boldsymbol{x\prec y}$ if $S$ contains a positive-length walk from $x$ to
$y$, and $\boldsymbol{x\preceq y}$ if $x=y$ or $x\prec y$. Then
\begin{equation}\label{op:order}
 x\prec y\quad\Longleftrightarrow\quad
 \lambda(x)<\lambda(y)\quad\text{or}\quad
 \lambda(x)=\lambda(y)\text{ and this layer is mixed}.
\end{equation}
If $\lambda(x)<\lambda(y)$ and $x,y$ are in different parts, then $xy\in A(S)$ by the topological order. If they are in the same part, the other part meets an intermediate layer or a mixed end layer by construction. In the former case there is an $(x,y)$-path through a vertex of the other part; in the latter case the mixed layer gives an $(x,y)$-walk. A mixed layer is strong and of order at least two, so $x\prec y$ also holds for vertices in the same mixed layer. Conversely, no walk goes backwards between layers or has positive length within a pure layer. This proves~\eqref{op:order}.

If one mixed layer contains $I$, every arc set is admissible. Otherwise fix distinct $s,t\in I$ in the last and first layers meeting $I$, respectively. We claim that $F$ is admissible if and only if $S+F$ contains an $(s,t)$-path. Necessity follows from the definition. Conversely, the ends of such a path can be replaced by any vertices of $I$ in the corresponding layers: mixed layers are strong, and vertices of a pure layer in $I$ have identical in- and out-neighbourhoods in $S+F$ by the ordering of the components and the definition of $S$. Hence every vertex of $I$ in the last layer meeting $I$ reaches every vertex of $I$ in the first (also when the layers coincide). By~\eqref{op:order}, every vertex of $I$ in an intermediate layer reaches the last layer and is reachable from the first. Thus all vertices of $I$ are in one strong component of $S+F$.

An \textbf{arc sequence} is an ordered list $P=(e_1,\ldots,e_\ell)$ of all arcs of $D[H]$ occurring on an $(s,t)$-walk in $D$, in the order in which they occur (with repetitions allowed). Writing $e_k=u_kv_k$, $v_0=s$ and
$u_{\ell+1}=t$, it follows that $P$ is an arc sequence if and only if
\begin{equation}\label{eq:links}
                  v_{k-1}\preceq u_k\qquad(1\le k\le\ell+1).
\end{equation}
By the preceding equivalence, $F$ is admissible if and only if all arcs of some arc sequence belong to $F$. When one mixed layer contains $I$, we take the empty
list as the only arc sequence.

By~\eqref{eq:links}, the following observation holds.
\begin{observation}\label{obs:delete}
Deleting $e_p,\ldots,e_r$ from an arc sequence leaves an arc sequence if and only if $v_{p-1}\preceq u_{r+1}$. A subsequence is an arc sequence if and only if this condition holds for each maximal interval of omitted positions.
\end{observation}

An arc sequence is \textbf{reduced} if no proper subsequence is an arc sequence.
Let $P$ be a nonempty reduced arc sequence and let $L$ be a shortest $(s,t)$-walk whose arcs in $D[H]$, in order, form $P$. If $L$ repeats a vertex, deleting the corresponding closed subwalk either gives a shorter walk realising $P$ or gives a walk realising a proper subsequence of $P$, contrary to the choice of $L$ or the definition of a reduced arc sequence. Hence $L$ is a path, so a reduced
arc sequence has distinct tails and distinct heads, and $\ell\le b$.
Let $\boldsymbol{\mathcal P}$ denote the family of reduced arc sequences. Since $D$ is strong, $D$ has an $(s,t)$-path whenever $s,t$ are chosen, so $\mathcal P\ne\varnothing$. As the arcs of a reduced arc sequence are distinct, we also identify it with the set of its arcs when the order is irrelevant.

\medskip
\noindent\textbf{Factors and covers containing prescribed arcs.}

Form a bipartite graph with two copies of $V(D)$, called rows and
columns. Join row $u$ to column $v$ if $uv\in A(D)$. A matching corresponds to a path-cycle factor $M$, since the corresponding arcs give every vertex in-degree and out-degree at most one. As each path component has one fewer arc than vertices and each cycle component has equally many arcs and vertices, $p(M)=n-|M|$. A cover of $D$ corresponds to an edge cover of the bipartite graph.

For $R\subseteq A(D[H])$ let $U_R,V_R$ be its sets of tails and
heads. Delete the rows in $U_R$ and columns in $V_R$, and let $\nu_R$
be the matching number of the remaining graph. Every cover uses at
least $2a$ arcs incident with $I$, since $I$ is independent. Write $\boldsymbol{2a+g(R)}$ for the minimum number of arcs in a cover containing $R$. Thus
$g(R)\le g(R')$ whenever $R\subseteq R'$.

For $X,Y\subseteq H$, let $N_I^+(X)$ be the set of vertices of $I$ receiving
an arc from $X$, and $N_I^-(Y)$ the set sending an arc to $Y$.
Let $N_I^\pm(u)=N_I^\pm(\{u\})$ and define
\[
 \boldsymbol{f(X,Y)}=|X|+|Y|-|N_I^+(X)|-|N_I^-(Y)|.
\]
\begin{lemma}\label{op:hall}
For every $R\subseteq A(D[H])$ a smallest cover containing $R$ has
$|R|+2n-|U_R|-|V_R|-\nu_R$ arcs and can be found in $O(n^3)$ time.
Moreover,
\begin{equation}\label{op:value}
 g(R)=|R|+\max_{\substack{X\subseteq H\setminus U_R,\ Y\subseteq H\setminus V_R\\ X\nrightarrow Y}} f(X,Y).
\end{equation}
If the arcs of $R$ have distinct tails and distinct heads, then
\begin{equation}\label{op:charge}
 g(R)=\max_{X,Y\subseteq H,\ X\nrightarrow Y}
 \bigl(f(X,Y)+|\{uv\in R:u\notin X,\ v\notin Y\}|\bigr).
\end{equation}
\end{lemma}
\begin{proof}
A maximum matching after deleting the rows in $U_R$ and columns in $V_R$ covers $2\nu_R$ of the $2n-|U_R|-|V_R|$ remaining copies. Since $D$ is strong, each unmatched copy has an incident edge in the original bipartite graph. No edge joins two unmatched copies, by the maximality of the matching. Choosing one such edge for each unmatched copy and adding the edges corresponding to $R$ gives an edge cover with $|R|+\nu_R+(2n-|U_R|-|V_R|-2\nu_R)$ edges, proving the upper bound.
At most $n$ augmentations, each found in $O(n^2)$ time, suffice
for the matching. By Theorem~\ref{thm:konig} a largest independent set after the
deletions has size $2n-|U_R|-|V_R|-\nu_R$. Since no arc in $R$ covers any copy in this independent set and each other arc covers at most one, every cover containing $R$ has at least $|R|+2n-|U_R|-|V_R|-\nu_R$ arcs, proving the claimed equality.

To derive~\eqref{op:value}, fix sets $X,Y\subseteq H$ with $X\nrightarrow Y$ as the rows and columns in $H$ of an independent set in the original bipartite graph. Since $I$ is independent, the largest
independent set with precisely these copies of $H$ has rows and columns
\begin{equation}\label{eq:independent}
 X\cup (I\setminus N_I^-(Y)),\qquad Y\cup (I\setminus N_I^+(X)),
\end{equation}
respectively. After the deletions of the rows in $U_R$ and the columns in $V_R$, precisely $2a+f(X,Y)-|X\cap U_R|-|Y\cap V_R|$ of these copies remain and form an independent set.
Conversely, every independent set in the remaining graph extends to
one of the form \eqref{eq:independent} by adding copies in $I$.
Thus the maximum of $f(X,Y)-|X\cap U_R|-|Y\cap V_R|$ over all
$X\nrightarrow Y$ equals the maximum of $f$ over the restricted
pairs in \eqref{op:value}. Substituting this expression for the independence number in the formula for a smallest cover and subtracting $2a$ gives~\eqref{op:value}.
To derive~\eqref{op:charge}, suppose that the arcs of $R$ have distinct tails and distinct heads. $|X\cap U_R|+|Y\cap V_R|$
counts the arcs of $R$ with tail in $X$ or head in $Y$. No arc is
counted twice since $X\nrightarrow Y$. Subtracting this count from
$|R|$ gives \eqref{op:charge}.
\end{proof}

For a fixed pair $X\nrightarrow Y$ call an arc $uv$ of $D[H]$
\textbf{charged at $(X,Y)$} if $u\notin X$ and $v\notin Y$. Write $\boldsymbol{\phi_R(X,Y)}$ for the
expression maximised in \eqref{op:charge}. The proof gives the identity
\begin{equation}\label{eq:split}
 \phi_R(X,Y)=|R|+
 \bigl(|X\setminus U_R|-|N_I^+(X)|\bigr)+
 \bigl(|Y\setminus V_R|-|N_I^-(Y)|\bigr)
\end{equation}
whenever $R$ has distinct tails and distinct heads.

For every $P\in\mathcal P$, the arcs of $P$ have distinct tails and heads, so the corresponding edges form a matching. A maximum matching in the bipartite graph after the prescribed deletions extends this matching to a factor with $|P|+\nu_P$ arcs. Since a factor $M$ has $n-p(M)$ arcs, this factor has the fewest
paths among those containing $P$. The same matching gives a smallest
cover containing $P$, with $2n-|P|-\nu_P$ arcs. Every admissible arc set contains a reduced arc sequence, so
\begin{equation}\label{eq:matchingfinal}
 \tau(D)=n+\rho(D)=2n-\max_{P\in\mathcal P}(|P|+\nu_P).
\end{equation}

\medskip
\noindent\textbf{Converting admissible covers.}

To prove $\sigma(D)\le\tau(D)$, first consider covers $F$ for which $S+F$ is strong.

A \textbf{replacement walk} for an arc $pq$ deleted from $F$ is a $(p,q)$-walk in the resulting subdigraph. If every deleted arc has a replacement walk, reachability in $F$ is preserved by replacing arcs on paths by their walks. The new subdigraph is a cover, since the first and last arcs of each walk supply the required out- and in-degree.

We identify a strong component with its vertex set and call it
\textbf{cyclic} if it has at least two vertices. A \textbf{terminal
component} is a source or a sink of the condensation, counted once
if it is both. Since every vertex of a cover has positive in-degree and out-degree and loops are forbidden, every source and every sink component is cyclic. By acyclicity of the condensation, each vertex is reachable from a source and reaches a sink.

Every induced subdigraph of $D$ is a semicomplete multipartite digraph. By Theorem~\ref{thm:yeo}, the cycles of a minimum cycle factor of any induced subdigraph can be ordered so that, for each arc $uv$ from a later cycle to an earlier cycle, the successor $u^+$ of $u$ and the predecessor $v^-$ of $v$ on their respective cycles belong to the same partite set. Since $u^+\ne v^-$ and the only possible partite set of order at least two in $D$ is $I$,
\begin{equation}\label{eq:yeo}
                 u^+,v^-\in I,\qquad u,v\in H.
\end{equation}

The following lemma joins two cycles by a path going from a later cycle to an earlier one. In Lemma~\ref{lem:exchange}, the reduction in the number of arcs compensates for the addition of a new arc.

\begin{lemma}\label{lem:join}
Let $C_1,C_2$ be vertex-disjoint cycles of $F$ satisfying
\eqref{eq:yeo} for every arc of $D$ from $C_2$ to $C_1$.
Let $P$ be a path in $F$ from $u\in V(C_2)$ to $v\in V(C_1)$
internally disjoint from both cycles. Let $i=v^-$ on $C_1$ and
$j=u^+$ on $C_2$. There is a cover of at most $|F|$ arcs preserving
reachability in $F$ in which $C_1,C_2$ and $P$ have all their vertices
in one strong component. Unless $i,j\in I$, at most $|F|-1$ arcs suffice.
\end{lemma}
\begin{proof}
Every arc of $S$ between the cycles goes from $C_1$ to $C_2$ by
\eqref{eq:yeo}. If $ij\in A(D)$, set $G=F-\{iv,uj\}+ij$. Since $P$ is internally disjoint from $C_1,C_2$, the segments of the two cycles and $P$ together with $ij$ form a cycle in $G$ with vertex set $V(C_1)\cup V(C_2)\cup V(P)$. As $iv,uj$ are distinct arcs, $|G|\le|F|-1$.

Suppose that $i,j\in I$. Then $j^+\in H$ since $I$ is independent. As $i,j^+$ lie on different cycles, the order of the cycles gives $ij^+\in A(S)$. Replace $iv$ by $ij^+$ and retain $uj$.
Follow $P$ to $v$, then $C_1$ to $i$, the arc $ij^+$ and $C_2$
from $j^+$ to $u$. This cycle omits only $j$. The arcs $uj,jj^+$ place $j$ in the
same strong component as $u$, even if $j^+=u$.

Otherwise $ij\notin A(D)$ and $ji\in A(D)$. By \eqref{eq:yeo},
$i,j\in H$ and $i^-,j^+\in I$. Thus $i^-j,ij^+\in A(S)$.
Replace $i^-i,iv,uj,jj^+$ by the three arcs of $i^-\,j\,i\,j^+$.
This path completes a cycle with $P$ and the segments of $C_1$
from $v$ to $i^-$ and of $C_2$ from $j^+$ to $u$. Either segment
may have length zero. In all three cases, all vertices of $C_1,C_2,P$ lie in one strong component of the new subdigraph. Hence every deleted arc has a replacement walk, since both ends lie in this component. The first and third cases decrease the number of arcs by at least one; the second does not increase the number of arcs.
\end{proof}

\begin{lemma}\label{lem:normal}
In $O(n^{12})$ time one can obtain a cover $F'$ with $|F'|\le |F|$
preserving reachability in $F$ such that the cyclic components of
$F'$ admit the following order.
\setcounter{condition}{0}
\begin{itemize}[wide=17pt,nosep]
\conditem{cond:two} For every arc $uv$ of $D$ from a later component
to an earlier one, \eqref{eq:yeo} holds for every choice of internal
cover arcs $uu^+$ and $v^-v$ in the respective components.
In particular no such arc belongs to $S$.
\conditem{cond:three} No later component reaches an earlier one in the cover.
\end{itemize}
\end{lemma}
\begin{proof}
For each internal arc $pq$ of a cyclic component choose the cycle
formed by $pq$ and a shortest $(q,p)$-path in that component.
Break ties by a fixed vertex order, so the chosen cycles in a
component depend only on its internal arcs.

Consider two chosen cycles in different components. If the subdigraph
of $D$ induced by their union has a Hamilton cycle, replace the two
cycles by this Hamilton cycle. Otherwise they form a cycle factor
with the fewest cycles on their union. Theorem~\ref{thm:yeo} gives an order
satisfying \eqref{eq:yeo}. An arc between opposite parts forces the
order. If both cycles lie in $H$, all arcs between them go forwards.

Suppose that no two chosen cycles in distinct components can be joined into a Hamilton cycle on their union. The next claim is that two intersecting chosen cycles in one component have the same order relative to any chosen cycle in another component. Compare a common vertex with a vertex of the other cycle
in the opposite part. If there is none, the common vertex and the
whole other cycle lie in $H$, so \eqref{eq:yeo} again forces the same
order. Every internal arc of a cyclic component belongs to a chosen cycle. Thus the intersection graph of these cycles is connected, because otherwise the component would have a partition into two nonempty sets with no arc between them. It follows that the order of two chosen cycles in different components depends only on the two components. Orienting an edge from an earlier component to a later one in each comparison gives a tournament on the cyclic components.

If the tournament has a directed triangle, take one of the chosen cycles from each of the three components in cyclic order. Delete an arc $p_iq_i$
of the $i$th cycle, choosing $p_i\in I$ whenever possible. Each
$q_i\in H$. Either $p_i\in I$ or its cycle lies in $H$, so
\eqref{eq:yeo} excludes $q_{i+1}p_i$ in both cases (indices modulo
three). The arcs $p_iq_{i+1}$ therefore exist and join the cycles
into one.

If the auxiliary tournament contains no directed triangle, it is transitive and hence gives a linear order of the cyclic components. Since every internal arc of each component lies on a chosen cycle,~\partref{cond:two} holds for every choice of the two arcs. If \partref{cond:three} fails, a path from a later component to
an earlier one meets two consecutive cyclic components in decreasing
order. Apply Lemma~\ref{lem:join} to the segment between them and
chosen cycles through its ends. Its interior meets no cyclic component.

Each merger puts at least two different strong components into the same strong component, preserves reachability in the original cover and does not increase the number of arcs. Hence the number of strong components decreases strictly at each merger. Repeat until no merger is possible.
There are at most $n$ rounds. In each, testing $O(n^4)$ pairs of
chosen cycles takes $O(n^{11})$ time. Finding the cycles, comparing
components and finding a triangle or a path take $O(n^4)$ time
by direct searches.
\end{proof}

\Needspace{4\baselineskip}\medskip
\noindent\textbf{An exchange at the last cyclic component.}

Call $F$ \textbf{ordered} if no merger in the proof of Lemma~\ref{lem:normal} is possible. Let $T$ be the last cyclic component of $F$ in the order given by this lemma. If $T$ is not a sink, then it reaches another sink component, which is cyclic and precedes $T$, contrary to~\partref{cond:three} of Lemma~\ref{lem:normal}. Hence $T$ is a sink.
Suppose that $F$ is ordered but not strong. For a path $P$ in $S+F$
define the \textbf{cost} of $P$ to be $|A(P)\setminus F|$. Let
\begin{equation}\label{eq:potential}
 d(F)=|\{\text{terminal components of }F\}|,\qquad
 k(F)=\min_P |A(P)\setminus F|,
\end{equation}
where $P$ runs from $T$ to a different terminal component of $F$.
Such a terminal component exists since $F$ is not strong. Since $S+F$ is strong, there is a path $P$ from $T$ to a different terminal component; it has at most $n-1$ arcs. Since $T$ is a sink of $F$, at least one arc of $P$ lies outside $F$. Consequently, $1\le k(F)<n$. Our exchange may split $T$. We shall show that
after reordering, either $d(F)$ decreases or it stays the same and
the minimum cost decreases.

Choose a path $P$ of cost $k(F)$ from $T$ to a terminal component $A\ne T$, and take the subpath beginning at the last vertex of $P$ in $T$. The cost of this subpath is $k(F)$ by the definition of $k(F)$. The first arc belongs to $S\setminus F$ because $T$ is a sink of $F$. Let $x_0$ be the head of this arc. If $x_0$ lies in a cyclic component, that component precedes $T$, so the first arc of $P$ contradicts~\partref{cond:two} of Lemma~\ref{lem:normal}. Hence $x_0$ lies on no cycle of $F$. Among the vertices on no
cycle of $F$ that reach $x_0$ in $F$ and receive an arc of $S$ from
$T$, choose $x$ so that no other such vertex reaches $x$ in $F$.
Such a vertex $x$ exists since $x_0$ has the required properties and the reachability relation in $F$ restricted to vertices lying on no cycle is a partial order. Concatenate a path of $F$ from $x$ to $x_0$ and the subpath of $P$ from $x_0$ to $A$. The resulting walk $Q$ avoids $T$, since $T$ is a sink of $F$ and $x_0$ lies outside $T$. Moreover, the first arc of $P$ is omitted and the initial path uses only arcs of $F$. Hence $Q$ uses at most $k(F)-1$ arcs outside $F$, counted with multiplicity.

Since every vertex has positive in-degree in $F$, following predecessors of $x$ eventually reaches a vertex on a cycle of $F$. Stop at the first vertex in a cyclic component $C$. Reversing the order in which these predecessors were chosen gives the following path in $F$
\begin{equation}\label{eq:chain}
                 w_0 w_1\cdots w_r x,\qquad w_0\in C.
\end{equation}
Here $C\ne T$, $r$ may be zero and $w_1,\ldots,w_r$ lie on no cycle.
No arc of $S$ goes from $T$ to $w_0$, by Lemma~\ref{lem:normal}\partref{cond:two} since $C$ precedes $T$. If some arc of $S$ goes from $T$ to $w_h$ for $1\le h\le r$, then $w_h$ is a vertex lying on no cycle of $F$ which reaches $x_0$ via $x$, contrary to the choice of $x$. Thus no arc of $S$ goes from $T$ to $w_h$ for any $h\in[0,r]$. Since vertices in opposite parts are adjacent, every $w_h$ sends an arc of $S$ to every vertex in $T$ in the opposite part.

\begin{figure}[tbp]
\centering
\begin{tikzpicture}[x=1.37cm,y=1.02cm,>=Stealth,thick,
 v/.style={draw,circle,minimum size=6.9mm,inner sep=1pt,font=\small},
 t/.style={v,draw=blue!60!black,fill=blue!7},
 r/.style={v,draw=teal!65!black,fill=teal!10},
 add/.style={->,dashed,blue!70!black}]
\node[font=\small] at (-1,1.2) {Before};
\node[t] (j) at (1,1.2) {$j$};
\node[t] (d) at (3,1.2) {$h$};
\node[t] (u) at (5,1.2) {$u$};
\node[v] (p) at (0,0) {$p$};
\node[r] (v) at (2,0) {$r_1$};
\node[r] (w) at (4,0) {$r_2$};
\node[v] (x) at (6,0) {$x$};
\draw[->] (j)--(d);\draw[->] (d)--(u);
\draw[->] (u) to[bend right=23] (j);
\draw[->] (p)--(v);\draw[->] (v)--(w);\draw[->] (w)--(x);
\draw[add] (u)--(x);
\node[font=\small] at (-1,-1.4) {After};
\foreach \a/\b/\c/\e in {0/p/p/v,1/j/j/t,2/v/r_1/r,3/d/h/t,4/w/r_2/r,5/u/u/t,6/x/x/v}{
\node[\e] (n\b) at (\a,-1.4) {$\c$};}
\foreach \a/\b in {p/j,j/v,v/d,d/w,w/u,u/x}{\draw[->] (n\a)--(n\b);}
\draw[->,densely dotted] (nx) to[bend left=40] node[below,font=\small] {$F$-path to $c=h$} (nd.south);
\end{tikzpicture}
\caption{The exchange in Lemma~\ref{lem:exchange} for $d=p$, $c=h$,
$u\in I$, $J=jhu$ and $R=r_1r_2$. The dashed arc $ux$ lies in
$S\setminus F$. The path $pjr_1hr_2ux$ respects the orders on $J$
and $R$. The dotted $(x,h)$-path of $F$ is retained.}\label{fig:weave}
\end{figure}
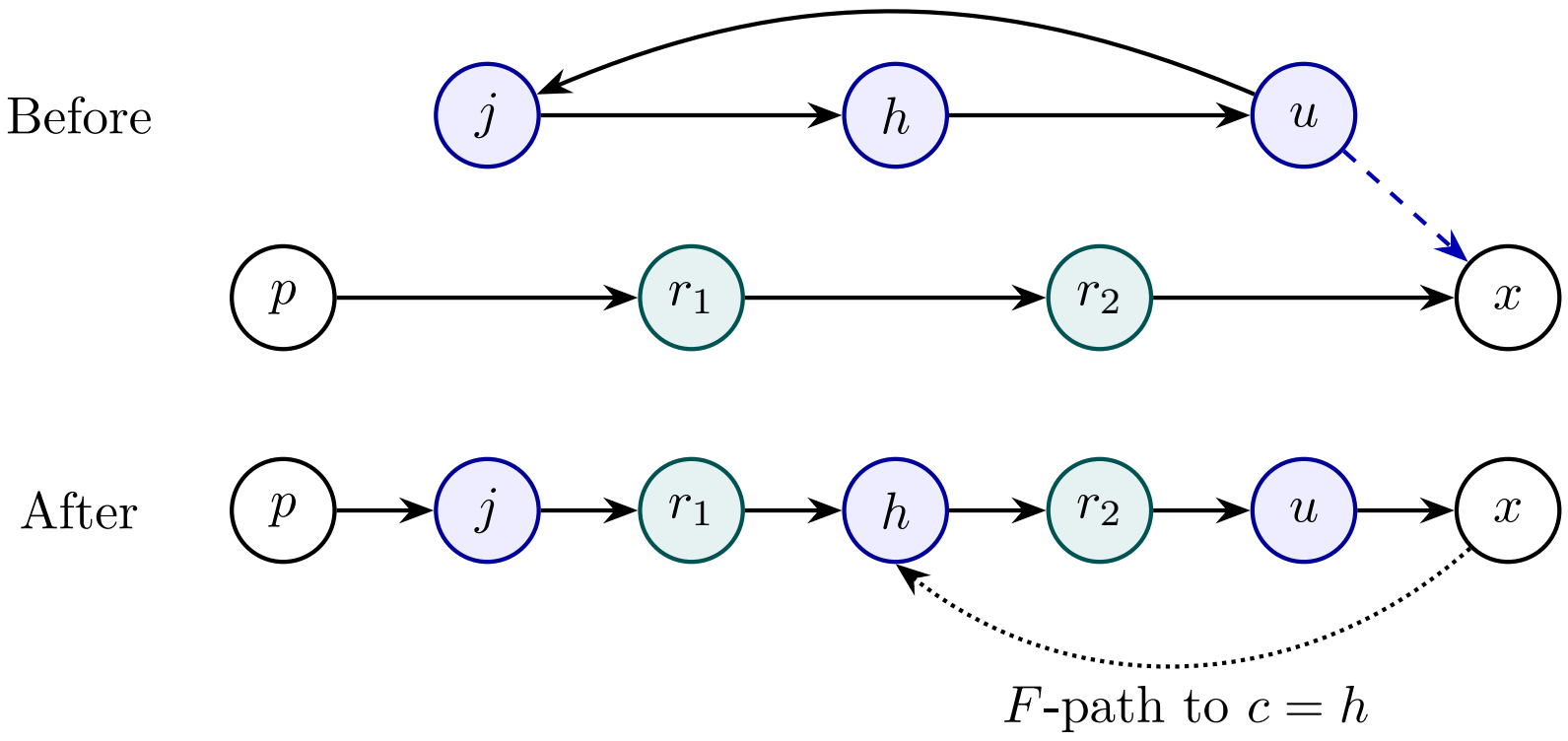

\begin{lemma}\label{lem:exchange}
There are an arc $uj$ of $F[T]$ with $ux\in A(S)$ and a cover $G$
with $|G|\le |F|$ satisfying the following conditions.
\setcounter{condition}{0}
\begin{itemize}[wide=17pt,nosep]
\conditem{ex:one} The vertices $u,x$ lie in the same strong component
of $G$, and every vertex of $T$ reaches $u$ in $G$.
\conditem{ex:two} Each arc of $F$ other than $uj$ has a replacement
walk in $G$. There is a $(u,j)$-walk in $S+G$.
\conditem{ex:three} Both ends of every arc in the symmetric difference
of $F$ and $G$ reach $u$ in $G$.
\conditem{ex:entry} Some vertex outside $T$ reaches $j$ in $G$.
\end{itemize}
\end{lemma}
\begin{proof}
Choose $u\in T$ sending an arc of $S$ to $x$ and an arc $uj$ of
$F[T]$, subject to a further restriction in the second case below.
Let $J$ be the $(j,u)$-path left by deleting $uj$ from a cycle of
$F[T]$ containing $uj$.

When $j\in I$, the following exchange is available. We use it only in Case~1 with $i,j\in I$ and in Case~2 with $j\in I$. Since $uj,w_rx\in F$ and $ux\in A(S)$, we have $u,w_r\in H$ and $x\in I$. The property of the chain~\eqref{eq:chain} proved above gives $w_rj\in A(S)$.
The exchange replaces $uj,w_rx$ by $ux,w_rj$. The path $w_rJx$ replaces $w_rx$ and starts outside $T$.

\smallskip\noindent\textbf{Case 1.} \emph{In $F$, $x$ reaches a cyclic component other than $T$.}

A path in $F$ from $x$ to such a component avoids the sink $T$.
Stop at its first vertex $v$ in a cyclic component and let $i$
precede $v$ on a cycle of that component. By
Lemma~\ref{lem:normal}\partref{cond:two} the two cycles satisfy
\eqref{eq:yeo}. If $i,j$ are not both in $I$, apply
Lemma~\ref{lem:join} in $F\cup\{ux\}$ to the path from $u$ through $x$ to
$v$. Its interior misses both cycles. The application of Lemma~\ref{lem:join} is valid since the internal vertices of the path avoid both cycles and the order of the cyclic components gives~\eqref{eq:yeo}. Since $i,j$ are not both in $I$, the resulting cover has at most $|F\cup\{ux\}|-1\le|F|$ arcs. All ends of the changed arcs lie in a strong component containing $u,x,j$. In particular, $x$ reaches $j$.

Suppose that $i,j\in I$. Exchange $uj,w_rx$ for $ux,w_rj$ as above
and replace $iv$ by $ij^+$, where $j^+$ follows $j$ on $J$.
Since $j^+\in H$, the component order gives $ij^+\in A(S)$.
Follow $ux$, the path from $x$ to $v$, the cycle from $v$ to $i$,
then $ij^+$ and $J$ from $j^+$ to $u$. This closed walk avoids $w_rx$
since neither old cycle contains $x$ and the path starting at $x$
does not return to $x$. It replaces $iv$ and joins $u$ and $x$ in
one strong component. The path $w_rJx$ remains and $uj\in A(S)$.

\smallskip\noindent\textbf{Case 2.} \emph{The only cyclic component reachable from $x$ in $F$ is $T$.}

Take a path in $F$ from $x$ to its first vertex $c$ in $T$. It
avoids every $w_h$, since otherwise $x$ would lie on a cycle of $F$.
The next aim is to choose $uj$ with $ux\in A(S)$ such that
\begin{equation}\label{eq:entry}
       u\in I\quad\text{or}\quad j\in I\quad\text{or}\quad
       xj\in A(S)\quad\text{or}\quad j=c.
\end{equation}
If $x\in H$, then $u\in I$. If $x\in I$, let $B$ consist of the
vertices of $T$ sending an arc to $x$. If $B\ne T$, choose an arc $uj$ of $F[T]$ with $u\in B$ and $j\in T\setminus B$, which exists since $B\ne\varnothing$ and $F[T]$ is strong. Then $j\in I$ or $jx\notin A(S)$ with $j\in H$. In the latter case $xj\in A(S)$ by the adjacency of the two parts. If $B=T$, choose an arc $uj$ of $F[T]$ entering $c$, so that $j=c$. In each case~\eqref{eq:entry} holds.

For $j\in I$ use the exchange of $uj,w_rx$ for $ux,w_rj$.
Suppose that $j\in H$. If some $w_h$ with $1\le h\le r$ sends an
arc to $j$, let $d=p$ be the last such vertex. Otherwise let $d=w_0$
and choose $p\in C$ with $pj\in A(D)$. If $C$ meets $I$ we can take
any $p\in C\cap I$. If $C\subseteq H$, no arc from $T$ to $C$ is
possible by \eqref{eq:yeo}. Write $dRx$ for the final segment of
\eqref{eq:chain} from $d$ to $x$, allowing $R$ to be empty. No vertex
of $R$ sends an arc to $j$. Hence every vertex of $R$ lies in $H$
and receives an arc from $j$.

The next claim is that there is a path $L$ starting at $j$ with $V(L)=V(J)\cup V(R)$, preserving the order on both $J$ and $R$. Start at $j$, which sends an arc to the successor of $j$ on $J$ and to the initial vertex of $R$ when $R$ is nonempty. Suppose that the path constructed so far ends at a vertex sending an arc to the first unused vertex of each unfinished path. If both paths have unused vertices, their first unused vertices are adjacent since $V(R)\subseteq H$. Append a first unused vertex that sends an arc to the other. The appended vertex sends an arc to its successor on the original path if the successor exists. Thus the required property is preserved. When only one path has unused vertices, append the rest of that path. This gives $L$.

Delete $uj$ and the arcs of $J$ and $dRx$, and add the arcs of $pLx$
as in Figure~\ref{fig:weave}. The last vertex of $L$ is $u$ or the
last vertex of $R$, so it sends an arc to $x$. The number of deleted arcs is $1+(|V(J)|-1)+(|V(R)|+1)=|V(J)|+|V(R)|+1$. The path $pLx$ has precisely $|V(J)|+|V(R)|+1$ arcs, so the exchange does not increase the number of arcs. The order on $L$
gives replacement paths for all arcs of $J$ and $R$. If $d\ne p$,
a $(d,p)$-path in $F[C]$ is unchanged since no internal arc of $C$
was deleted. From $p$ follow
$pLx$ to the first vertex of $R$, or to $x$ if $R$ is empty. This
replaces the first arc of $dRx$. When $R$ is nonempty its last
vertex reaches $x$ along $Lx$. So does $u$, even if $ux$ is absent.

In both subcases the path from $x$ to $c$ is unchanged and $j$
receives an arc from outside $T$. If $u$ or $j$ lies in $I$, then
$uj\in A(S)$. Otherwise \eqref{eq:entry} gives a walk in $S+G$
from $u$ to $x$ and then to $j$ via $xj$ or the path to $c=j$.

For every $v\in T$, there is a $(v,u)$-path in $F[T]$ since $F[T]$ is strong. Such a path avoids $uj$ because $u$ is the terminal vertex. Replacing any deleted arcs on this path by their replacement walks shows that every vertex of $T$ reaches $u$ in $G$. In Case 2
this also gives a walk from $x$ through $c$ to $u$. Let $v\notin T$ be an end of an arc in the symmetric difference of $F$ and $G$. In Case 1, $v$ lies in the component of $x$ or reaches $x$ along $w_rJx$. In Case 2, $v$ reaches $x$ along $w_rJx$ or $pLx$, first going from $d$ to $p$ if necessary. This proves \partref{ex:three}.
For each deleted arc other than $uj$, the replacement walk supplies an outgoing arc at the tail and an incoming arc at the head. Hence only the out-degree of $u$ and the in-degree of $j$ could become zero. By~\partref{ex:one}, $u$ and $x$ lie in one strong component of $G$ with $u\ne x$, so the out-degree of $u$ is positive. By~\partref{ex:entry}, a vertex outside $T$ reaches $j$ in $G$, so its in-degree is positive. Thus $G$ is a cover.
\end{proof}

\begin{proposition}\label{prop:outside}\label{sec:restore}
From any admissible cover $F$ of $D$ one can obtain in $O(n^{14})$
time a strong spanning subdigraph of $D$ with at most $|F|$ arcs.
\end{proposition}
\begin{proof}
\textit{Claim.} If $F$ is a cover and $S+F$ is strong, one can find in $O(n^{14})$ time a strong spanning subdigraph of $D$ with at most $|F|$ arcs.

Apply Lemma~\ref{lem:normal} to $F$, retaining the notation $F$ for the resulting ordered cover. If $F$ is not strong, apply Lemma~\ref{lem:exchange} and then Lemma~\ref{lem:normal} to the resulting cover $G$ to obtain an ordered cover $F'$. By
Lemma~\ref{lem:exchange}\partref{ex:two}, $S+G$ and hence $S+F'$ are
strong. If $F'$ is not strong, we need to show that
$(d(F'),k(F'))$ is lexicographically smaller than $(d(F),k(F))$.

\smallskip\noindent\textbf{Counting terminal components.}
Mark one vertex in each terminal component of $F$ other than $T$,
and mark $x$. There are $d(F)$ marks. Each vertex outside $T$ is
reachable in $G$ from the mark of a source of $F$, since a path to
that vertex in $F$ avoids the sink $T$. By \partref{ex:entry} this
holds also for $j$, and hence for all of $T$ since paths in $F[T]$
starting at $j$ avoid $uj$. Conversely, follow a path in $F$ from
any vertex to the mark of a sink other than $T$ or to the first
vertex in $T$. In the latter case continue to $x$ in $G$ by
\partref{ex:one}. In both directions we used replacement walks in
$G$ only for arcs other than $uj$.

Lemma~\ref{lem:normal} preserves all these reachabilities in $F'$. Thus every source of $F'$
contains the mark of an old source, and each sink contains the mark
of an old sink or $x$. Hence $d(F')\le d(F)$. Suppose that equality
holds. Since every terminal component of $F'$ contains at least one mark and the number of marks is $d(F)=d(F')$, each terminal component of $F'$ contains exactly one mark and every mark belongs to a terminal component. The component $T'$ containing
$x,u$ is a sink, since a source containing $x$ would contain another
mark. The vertices of $A$ remain mutually reachable by \partref{ex:two}.
As $A$ contains a different mark, it lies in a terminal component
of $F'$ distinct from $T'$.

\smallskip\noindent\textbf{Locating $T'$ in the new order.}
Let $B$ be the set of vertices reaching $u$ in $F'$ and let
$W=V(D)\setminus B$. By \partref{ex:one} and \partref{ex:three},
$T\subseteq B$ and $G[W]=F[W]$. Throughout the ordering of $G$ no
arc goes from $W$ to $B$, since reachability at every stage persists
in $F'$. Every cyclic component of $F$ other than $T$ remains
mutually reachable, so lies wholly in $B$ or wholly in $W$.

Suppose that a first merger meets $W$. All vertices involved become
mutually reachable, so all lie in $W$. Up to this merger the cover
on $W$ is still $F[W]$, and paths with both ends in $W$ cannot leave
$W$. The cyclic components in $W$ and their chosen cycles are therefore
those of $F$ in $W$. Their relative order is unchanged, since the arcs of $D$ between the chosen cycles determine each comparison. The same pair of cycles, triangle of components
or path from a later component to an earlier one would have allowed a
merger in $F$, contrary to its being ordered. Thus $F'[W]=F[W]$.

Every cyclic component in $B$ other than $T'$ precedes $T'$ by
Lemma~\ref{lem:normal}\partref{cond:three}. Each cyclic component $K$
in $W$ was already a cyclic component of $F$ and preceded $T$. If some $p\in K$ is in the part opposite to
$u$, the arc $pu$ of $S$ forces $K$ to precede $T'$. If no such $p$ exists,
$u\in H$ and $K\subseteq H$. For any $p\in K$ an internal predecessor of $p$
in $F[K]$ lies in $H$, excluding $up$ by \eqref{eq:yeo}. An internal
successor of $p$ in $F'[K]$ likewise lies in $H$, so $pu$ cannot
be a backward arc in the new order.
Since $pu$ exists, $K$ precedes $T'$. Hence $T'$ is last.

\smallskip\noindent\textbf{Decreasing the cost.}
By the choice of $Q$, the walk from $x$ to $A$ avoids $T$ and uses at most $k(F)-1$ arcs of $S\setminus F$. In particular $uj\notin A(Q)$, so~\partref{ex:two} of Lemma~\ref{lem:exchange} and the preservation of reachability in Lemma~\ref{lem:normal} give replacement walks in $F'$ for all arcs of $Q$ belonging to $F$. Replacing these arcs and deleting closed subwalks gives a path in $S+F'$ from $T'$ to the terminal component containing $A$ with at most $k(F)-1$ arcs outside $F'$. As $T'$ is the last cyclic component, the definition of $k(F')$ gives $k(F')\le k(F)-1<k(F)$.

Both coordinates in \eqref{eq:potential} are at most $n$, so at most
$n^2$ exchanges suffice. In each round we find a minimum-cost path
with lengths zero on $F$ and one on $S\setminus F$. This and the
other path searches take $O(n^3)$ time, and ordering the cover takes
$O(n^{12})$ time by Lemma~\ref{lem:normal}.

\smallskip
\noindent\textbf{The general case.}
Let $U$ be the strong component of $S+F$ containing $I$. In a
topological order of the components let $L$ and $R$ be the unions
of those before and after $U$, respectively. Since $L\cup R$ is disjoint from $I$, no arc of $S$ has both ends in this set. In the topological order of the strong components of $S+F$, no arc enters $L$ from outside $L$ and no arc leaves $R$ to outside $R$. As $F$ is a cover, each vertex of $L$ receives an arc of $F[L]$ and each vertex of $R$ sends an arc of $F[R]$. Hence $|F[L]|+|F[R]|\ge |L|+|R|$. For every vertex of $U$ with in-degree or out-degree zero in $F[U]$, choose an incoming or outgoing arc of $F$, respectively, with the other end outside $U$. These arcs are distinct, since an arc with exactly one end in $U$ accounts for only one missing degree. Restore each missing degree by an arc
of $(S+F)[U]$, which is strong of order at least $a\ge2$. The resulting cover $F_U$ of $D[U]$ has at most $|F|-|L|-|R|$ arcs, since the number of inserted arcs is at most the number of arcs of $F$ with precisely one end in $U$. Moreover, $F[U]\subseteq F_U\subseteq (S+F)[U]$, whence $S[U]+F_U=(S+F)[U]$. Apply the claim in $D[U]$ with parts
$I$ and $H\cap U$ to obtain a strong subdigraph $M$
on $U$ with at most $|F|-|L|-|R|$ arcs.

While $M$ is not spanning, we replace an arc $pq$ of $M$ by a
$(p,q)$-path with new internal vertices. This preserves strong
connectivity and adds one arc per new vertex. Each remaining vertex
lies in $H$. If such a vertex $z$ has both an in-neighbour and an
out-neighbour in $M$, take a walk of positive length in $M$ from
an in-neighbour of $z$ to an out-neighbour of $z$, using a closed walk
if the two coincide. Let $q$ be the first vertex after the start
with $zq\in A(D)$ and $p$ its predecessor. If $p$ is the start then
$pz$ exists by choice. Otherwise $zp$ is absent, so again $pz$ exists.
Use $pzq$.

Otherwise partition the remaining vertices into those receiving
arcs from all of $M$ and those sending arcs to all of $M$, with no
reverse arcs. Strong connectivity of $D$ makes both sets nonempty
and forces an arc $yz$ from the first to the second, since otherwise
no arc leaves the union of $V(M)$ and the first set. Replace any
arc $pq$ of $M$ by $pyzq$. The insertions use $|L|+|R|$ additional
arcs in total and take $O(n^3)$ time.
\end{proof}

\medskip
\noindent\textbf{Selecting the prescribed arcs.}

By~\eqref{eq:matchingfinal}, the remaining aim is to find a reduced arc sequence $P$
minimising $g(P)$. We call such an arc sequence \textbf{optimal}.

\begin{theorem}\label{op:result}
One can find in $O(n^{18})$ time a reduced arc sequence $P$ maximising
$|P|+\nu_P$ in \eqref{eq:matchingfinal} and a matching of size $\nu_P$
after deleting the rows in $U_P$ and the columns in $V_P$.
\end{theorem}

If the empty arc sequence is allowed, every cover and every path-cycle factor is admissible, and a maximum matching in the full bipartite graph attains~\eqref{eq:matchingfinal}. Otherwise apply Theorem~\ref{thm:hc} to $D$.
If $D$ has a Hamilton cycle $C$, take the arc sequence corresponding to the $(s,t)$-segment of $C$ and reduce it to $P$. Since every vertex has in-degree and out-degree one on $C$, its arcs give a matching of size $n$ containing $P$. Hence $|P|+\nu_P=n$, the largest possible value. This gives the desired sequence and matching in the Hamiltonian case. Conversely, if $\tau(D)=n$,
Proposition~\ref{prop:outside} gives a Hamilton cycle. It remains only to consider the case where no empty arc sequence is allowed and $D$ has no Hamilton cycle. By Proposition~\ref{prop:outside}, $\tau(D)\ge n+1$, and hence $k_*:=\min_{P\in\mathcal P}g(P)=\tau(D)-2a\ge b-a+1$. The following lemmas are proved under these assumptions.

For $X,Y\subseteq H$ with $X\nrightarrow Y$, let $i$ be the first
layer meeting $X$ and $j$ the last meeting $Y$. Use $i=m+1$ for
$X=\varnothing$ and $j=0$ for $Y=\varnothing$. Write
$H_{\ge i}=\bigcup_{h\ge i}H_h$ and $H_{\le j}=\bigcup_{h\le j}H_h$.

\begin{lemma}\label{op:overlaplemma}
Let $P$ be a reduced arc sequence and let $X,Y\subseteq H$ satisfy $X\nrightarrow Y$. Then
\begin{equation}\label{eq:overlap}
 \phi_P(X,Y)\le b+|X\cap Y|-|N_I^+(X)\cup N_I^-(Y)|.
\end{equation}
If $\phi_P(X,Y)>b-a+1$, there exists $z\in I$ such that
$yz\in A(S)$ for each $y\in Y$ and $zx\in A(S)$ for each $x\in X$.
In particular $j\le\lambda(z)\le i$.
\end{lemma}
\begin{proof}
Let $L$ be an $(s,t)$-path realising $P$. Consider a maximal subpath
$R$ of $L$ in $H$ with at least one arc, starting at $y$ and ending
at $x$. The number of uncharged arcs of $R$ is exactly
\[
 |(V(R)\setminus\{x\})\cap X|+|(V(R)\setminus\{y\})\cap Y|.
\]
The first term counts tails and the second counts heads. No arc is counted twice since $X\nrightarrow Y$. Hence the number of charged arcs of $R$ equals
\[
 |V(R)\setminus(X\cup Y)|-|V(R)\cap X\cap Y|-1
 +\mathbf{1}_{\{x\in X\}}+\mathbf{1}_{\{y\in Y\}},
\]
where $\mathbf{1}$ denotes the indicator of the stated condition. Thus the number of charged arcs is at most $|V(R)\setminus(X\cup Y)|$ unless $y\in Y$ and $x\in X$, in which case it is at most $|V(R)\setminus(X\cup Y)|+1$.

In this last case the successor $v$ of $x$ on $L$ exists and belongs
to $I$ since $t\in I$ and $R$ is maximal. If $yv\in A(D)$, replacing
the segment of $L$ from $y$ to $v$ by $yv$ deletes all arcs of $R$
from $P$, contrary to reduction. Thus $vy\in A(S)$, and $xv,vy$
give $v\in N_I^+(X)\cap N_I^-(Y)$. The maximal subpaths $R$ in $H$ are vertex-disjoint and have distinct successors on $L$. Hence each possible extra charged arc is accounted for by a different vertex of $N_I^+(X)\cap N_I^-(Y)$. Consequently, at most
$b-|X\cup Y|+|N_I^+(X)\cap N_I^-(Y)|$ arcs are charged. Adding $f(X,Y)$ to this bound gives~\eqref{eq:overlap}, by the identity $|N_I^+(X)|+|N_I^-(Y)|-|N_I^+(X)\cap N_I^-(Y)|=|N_I^+(X)\cup N_I^-(Y)|$.

Since $D[H]$ is semicomplete, two distinct vertices of $X\cap Y$ would yield an arc from $X$ to $Y$. Hence $|X\cap Y|\le1$.
Thus $\phi_P(X,Y)>b-a+1$ implies $|N_I^+(X)\cup N_I^-(Y)|<a$.
Any vertex $z$ of $I$ outside this union has the asserted adjacencies
and satisfies the layer inequalities by \eqref{op:order}.
\end{proof}

To shorten an arc sequence we seek a walk between specified vertices $u,v$
of $H$ using at most two arcs within $H$. Write $u\prec W$ if
$u\prec w$ for all $w\in W$, and define $W\prec v$ similarly.

\begin{lemma}\label{lem:access}
Let $R\subseteq A(D[H])$, $X\nrightarrow Y$, $u\in H\setminus X$
and $v\in H\setminus Y$. Suppose that some $z\in I$ receives an arc
from each $y\in Y$ and sends an arc to each $x\in X$. Assume that
one of the following holds.
\setcounter{condition}{0}
\begin{itemize}[wide=17pt,nosep]
\conditem{access:cover} $G$ is a smallest cover containing $R$,
$(X,Y)$ attains \eqref{op:value} for $R$, $u\notin U_R$ and $v\notin V_R$.
\conditem{access:ambient} $G=D$, $R$ has distinct tails and distinct
heads, and $(X,Y)$ is inclusion-maximal among the pairs attaining
\eqref{op:charge} for $R$.
\end{itemize}
Then at least one of the following holds.
\setcounter{acondition}{0}
\begin{itemize}[wide=17pt,nosep]
\aconditem{access:one} An $(u,v)$-walk in $S+G$ uses exactly one arc
of $G[H]$ and at least one arc of $S$.
\aconditem{access:two} There are arcs $uy,xv$ of $G$ with $y\in Y$
and $x\in X$, giving the walk $uyzxv$ in $S+G$.
\aconditem{access:none} $u\prec H_{\ge i}$ and $H_{\le j}\prec v$,
and $G$ has no arc from $H_{\ge i}$ to $H_{\le j}$.
\end{itemize}
In case~\partref{access:cover} each arc of $G[H]\setminus R$ has
either its tail in $X$ or its head in $Y$, but not both.
\end{lemma}
\begin{proof}
Let $J$ be the independent set in \eqref{eq:independent}. The first claim is that row $u$ and column $v$ each have a neighbour in $J$ along an edge corresponding to an arc of $G$.

In case~\partref{access:cover}, $|J|=2a+f(X,Y)=|G|-|R|$ and $R$
covers no vertex of $J$. Thus each arc of $G\setminus R$ covers
exactly one vertex of $J$, proving the last assertion. Row $u$ and column $v$ lie outside $J$. Since $G$ covers both and $R$ covers neither, each has a neighbour in $J$.

In case~\partref{access:ambient}, if row $u$ has no neighbour in $J$, then $\{u\}\nrightarrow Y$ and $N_I^+(u)\subseteq N_I^+(X)$. Adjoining $u$ to $X$ preserves $X\nrightarrow Y$, increases $f(X,Y)$ by one and loses at most one charged arc since the tails in $R$ are distinct. The enlarged pair thus also attains~\eqref{op:charge}, contrary to inclusion-maximality. Reversing arcs and interchanging rows and columns gives the same contradiction if column $v$ has no neighbour in $J$.

If $u\nprec w$ for some $w\in H_{\ge i}$, then $X\ne\varnothing$ and
either $\lambda(u)>i$ or $\lambda(u)=i$ with layer $i$ pure. Each out-neighbour
of $u$ in $I$ then lies strictly after layer $i$, so it receives an
arc from $X\cap H_i$. Thus row $u$ has no neighbour in the columns
$I\setminus N_I^+(X)$ of $J$, forcing $uy\in A(G)$ for some $y\in Y$.
Reversing arcs and the layer order gives $xv\in A(G)$ for some
$x\in X$ if $H_{\le j}\prec v$ fails.

If both arcs exist, we have \partref{access:two}. If only $uy$ exists, then $H_{\le j}\prec v$, so follow $uy$ by a positive-length $(y,v)$-walk in $S$. If only $xv$ exists, then $u\prec H_{\ge i}$, so precede $xv$ by a positive-length $(u,x)$-walk in $S$. Both
give \partref{access:one}. If neither exists, $u\prec H_{\ge i}$ and
$H_{\le j}\prec v$. Any arc of $G$ from $H_{\ge i}$ to $H_{\le j}$
now gives \partref{access:one} between two walks of positive length in $S$. In the
absence of such an arc we have \partref{access:none}.
\end{proof}

An arc $ww'$ of $D[H]$ \textbf{bypasses} $e_p,\ldots,e_r$ in an arc sequence
if $v_{p-1}\preceq w$ and $w'\preceq u_{r+1}$. By \eqref{eq:links}
we can replace these consecutive arcs by $ww'$.

\medskip
\noindent\textbf{Testing a bound on the size of a cover.}

Fix an integer $k\ge b-a+1$. To decide whether $\tau(D)\le 2a+k$ we shall test
an arc sequence $P=(e_1,\ldots,e_\ell)$ with $\ell\le b$. We allow repeated
vertices and arcs and reduce $P$ only after finding it.

For $r-p\ge2$, forbid every bypass $ww'$ of $e_p,\ldots,e_r$
for which
\begin{equation}\label{op:forbid}
                 v_{p-1}\prec w\quad\text{or}\quad w'\prec u_{r+1}.
\end{equation}
Thus at least one of the two connecting walks in $S$ must have
positive length for the bypass to be forbidden. The second condition is
\begin{equation}\label{op:window}
                         g(R)\le k
\end{equation}
for the set $R$ of distinct arcs in every sequence of at most five
consecutive arcs of $P$. Formula~\eqref{op:value} applies even if two
arcs of $R$ share a tail or a head.

For the third condition we estimate the two differences in
\eqref{eq:split} by matchings within layers. Let $a_i=|I_i|$,
$b_i=|H_i|$. In layer $i$ let $p_i,r_i$ count occurrences of tails
and heads of $P$, and let $U_i,V_i$ be the sets of these tails and
heads. Let $\nu_i^+$ be the matching number of the bipartite graph
of arcs from $H_i\setminus U_i$ to $I_i$, and $\nu_i^-$ that of
the arcs from $I_i$ to $H_i\setminus V_i$. For $H_i,H_j\ne\varnothing$
define
\[
 \alpha_i=\sum_{h\ge i}(b_h-p_h)-\sum_{h>i}a_h-\nu_i^+,\qquad
 \beta_j=\sum_{h\le j}(b_h-r_h)-\sum_{h<j}a_h-\nu_j^-.
\]
In particular the matching terms vanish in pure layers. For a
reduced arc sequence $p_i=|U_i|$, so Theorem~\ref{thm:konig} gives
\begin{equation}\label{eq:local}
 b_i-p_i-\nu_i^+=\max_{Z\subseteq H_i\setminus U_i}
 \bigl(|Z|-|N^+_{I_i}(Z)|\bigr).
\end{equation}
Indeed, taking $Z$ on the first side allows precisely
$I_i\setminus N^+_{I_i}(Z)$ on the other side of an independent set.
Reversing the arcs gives the corresponding formula for $b_j-r_j-\nu_j^-$.
Let $\alpha_{m+1}=\beta_0=0$. For all indices where both terms are
defined we require
\begin{equation}\label{op:interval}
 \ell+\alpha_i+\beta_j\le k
 \quad\text{if } i\ge j\ \text{and}\ H_{\ge i}\nrightarrow H_{\le j}.
\end{equation}

\begin{lemma}\label{op:sound}
A shortest optimal arc sequence has no bypass forbidden by \eqref{op:forbid}
and satisfies \eqref{op:window} and \eqref{op:interval} for $k=k_*$.
Conversely, if an arc sequence $P$ satisfies these three conditions for $k$,
then $g(P')\le k$ for every reduced arc sequence subsequence $P'$ of $P$.
\end{lemma}
\begin{proof}
\textit{Claim.} No three or more consecutive arcs of a shortest optimal arc sequence admit a bypass.

Let $P$ be a shortest optimal arc sequence and $F$ a smallest cover
containing $P$. Then $|F|=\tau(D)$. A shorter arc sequence using only arcs
of $F$ within $H$ would reduce to a shorter optimal arc sequence, a contradiction.

Suppose that $e=uv$ bypasses at least three consecutive arcs of $P$.
Replace these arcs by $e$ and reduce the resulting arc sequence. The new occurrence
of $e$ survives, since otherwise a proper subsequence of $P$ is an arc sequence. By Observation~\ref{obs:delete}, each further interval deleted must
be adjacent to $e$, since otherwise it could be deleted in $P$. Thus $e$
replaces an interval $e_p,\ldots,e_r$ with $r-p\ge2$, where
$v_{p-1}\preceq u$ and $v\preceq u_{r+1}$. Let $Q$ consist of the
retained arcs of $P$. Reduction gives $u\notin U_Q$ and $v\notin V_Q$.

The new reduced arc sequence is shorter than $P$, so $g(Q\cup\{e\})>k_*$ by the choice of $P$. Since $Q\subseteq P$, $g(Q)\le k_*$. Adding $e$ increases the size of a smallest cover containing $Q$ by at most one. Therefore
\[
 k_*<g(Q\cup\{e\})\le g(Q)+1\le k_*+1.
\]
Since $g(Q)$ and $g(Q\cup\{e\})$ are integers, both inequalities on the right are equalities. In particular, $g(Q)=k_*$ and $g(Q\cup\{e\})=k_*+1$. Hence $F$ is a smallest cover containing $Q$.
Choose $(X,Y)$ attaining \eqref{op:value} for $Q\cup\{e\}$.
By~\eqref{op:value}, $u\notin X$, $v\notin Y$ and $|Q|+1+f(X,Y)=g(Q\cup\{e\})=k_*+1$. Hence $|Q|+f(X,Y)=k_*=g(Q)$, so
$(X,Y)$ also attains \eqref{op:value} for $Q$. Since $Q\cup\{e\}$ is a reduced arc sequence and the chosen pair avoids all its tails and heads,~\eqref{op:charge} gives $\phi_{Q\cup\{e\}}(X,Y)=k_*+1>b-a+1$. Thus Lemma~\ref{op:overlaplemma} supplies the vertex $z$ needed for Lemma~\ref{lem:access}. Apply Lemma~\ref{lem:access}\partref{access:cover}
with $R=Q$ and $G=F$.

In \partref{access:one} or \partref{access:two} substituting the
$(u,v)$-walk for $e$ gives a shorter arc sequence using at most two arcs
of $F[H]$ in place of $e_p,\ldots,e_r$. Hence \partref{access:none}
holds. In particular $u\prec X$ and $Y\prec v$. Each omitted arc
lies in $F[H]\setminus Q$, so exactly one of $u_h\in X$ and $v_h\in Y$
holds for $p\le h\le r$.

In case~\partref{access:none}, the omitted interval can be replaced by at most two of the original arcs as follows. If $v_p\in Y$, use $v_{p-1}\preceq u_p$, then $e_p$ and
$v_p\prec v\preceq u_{r+1}$. If $u_r\in X$, use
$v_{p-1}\preceq u\prec u_r$, then $e_r$ and $v_r\preceq u_{r+1}$. Otherwise $v_p\notin Y$ and $u_r\notin X$. Since precisely one of $u_r\in X$ and $v_r\in Y$ holds, $v_r\in Y$. Hence there exists a least index $h\in[p,r]$ with $v_h\in Y$. As $h>p$ and $v_{h-1}\notin Y$, it follows that $u_{h-1}\in X$. Keep $e_{h-1},e_h$ with their original connection
in $S$, joining $u$ to $u_{h-1}$ and $v_h$ to $v$ in $S$. Using the
connections at $v_{p-1}$ and $u_{r+1}$ gives a shorter arc sequence in
$S+F$ in every case, the desired contradiction.

Let $P$ be a shortest optimal arc sequence. The claim excludes the forbidden bypasses and $g(R)\le g(P)$ for $R\subseteq P$.
For $i,j$ in \eqref{op:interval}, take as $X$ the union of a maximising
set in \eqref{eq:local} and all vertices of $H$ of index greater than
$i$ except the prescribed tails. Define $Y$ by reversing arcs and
layer order, using layer $j$ and omitting prescribed heads. Take
$X=\varnothing$ for $i=m+1$ and $Y=\varnothing$ for $j=0$.
Then $X\nrightarrow Y$. Outside layer $i$ the out-neighbours of $X$
in $I$ have index greater than $i$. Thus $|X|-|N_I^+(X)|\ge\alpha_i$
and likewise $|Y|-|N_I^-(Y)|\ge\beta_j$. By \eqref{op:value},
$k_*=g(P)\ge\ell+f(X,Y)\ge\ell+\alpha_i+\beta_j$.

Conversely, let $P'$ be any reduced arc sequence subsequence of $P$.
Deleting one occurrence of an arc lowers $\ell$ by one. The value of $\alpha_i$ can increase only when the deleted occurrence has tail in $H_{\ge i}$; similarly, $\beta_j$ can increase only when the head lies in $H_{\le j}$. For a pair $(i,j)$ tested in~\eqref{op:interval}, the two increases cannot both occur, since $H_{\ge i}\nrightarrow H_{\le j}$. Each increase is at most one: the corresponding occurrence count decreases by one, while the matching number cannot decrease when a vertex becomes available. Thus the sum $\ell+\alpha_i+\beta_j$ does not increase at a deletion. Thus \eqref{op:interval}
holds for $P'$, even if the intermediate lists are not arc sequences.
We use the other two tests only at the original positions in $P$.

Suppose that $g(P')>k$. Choose an inclusion-maximal pair $(X,Y)$
attaining \eqref{op:charge} for $P'$. Since $k\ge b-a+1$,
Lemma~\ref{op:overlaplemma} gives $z$ as in Lemma~\ref{lem:access}
with $j\le\lambda(z)\le i$. Suppose first that
$H_{\ge i}\nrightarrow H_{\le j}$ and compute the layer quantities
for $P'$. If $X\ne\varnothing$, let $Z=(X\cap H_i)\setminus U_i$.
Since $X$ meets layer $i$, even if $Z$ is empty we have
\[
 |X\setminus U_{P'}|\le\sum_{h>i}(b_h-p_h)+|Z|,\qquad
 |N_I^+(X)|\ge\sum_{h>i}a_h+|N^+_{I_i}(Z)|.
\]
Indeed, every vertex of $I$ after layer $i$ receives an arc from
$X\cap H_i$. Subtracting and using \eqref{eq:local} bounds the first
difference in \eqref{eq:split} by $\alpha_i$. Reversing arcs and
layer order bounds the second by $\beta_j$. For an empty set the
corresponding difference is zero. Thus
$g(P')\le|P'|+\alpha_i+\beta_j\le k$, a contradiction.

Hence some arc of $D$ goes from $H_{\ge i}$ to $H_{\le j}$.
If no arc of $P'$ is charged, then
$g(P')=f(X,Y)\le g(\varnothing)\le g(\{e_1\})\le k$ by \eqref{op:window}.
Thus some arc is charged. Let $p,r$ be the positions in $P$ of the first and last charged arcs
of $P'$. Suppose that $r-p\ge5$. Apply
Lemma~\ref{lem:access}\partref{access:ambient} with $R=P'$, $G=D$,
$u=u_p$ and $v=v_r$. Reduction gives distinct tails and distinct heads.
The two charges give $u_p\notin X$ and $v_r\notin Y$. The pair $(X,Y)$ is inclusion-maximal and $G=D$, so all hypotheses of~\partref{access:ambient} of Lemma~\ref{lem:access} are satisfied. In particular, no condition that $u_p$ or $v_r$ avoid the prescribed end sets is needed.

\begin{figure}[!htbp]
\centering
\begin{tikzpicture}[x=1.23cm,y=1cm,>=Stealth,thick,font=\small,
group/.style={rounded corners=2pt,inner xsep=5pt,minimum height=7mm},
a/.style={draw=teal!65!black,fill=teal!6,group},
b/.style={draw=blue!65!black,fill=blue!5,group},
sarc/.style={->,densely dashed}]
\node (u) at (0,0) {$u_p$};
\node[a] (A) at (2.4,0) {$e_p,\ e_{p+1},\ e_{p+2}$};
\node (d) at (5,0) {$d$};
\node[b] (B) at (7.6,0) {$e_{p+3},\ \ldots,\ e_r$};
\node (v) at (10,0) {$v_r$};
\draw[->] (u)--(A);\draw[->] (A)--(d);
\draw[->] (d)--(B);\draw[->] (B)--(v);
\node (y) at (1.5,1) {$y\in Y$};
\node (z1) at (3.65,1) {$z$};
\node (z2) at (6.35,-1) {$z$};
\node (xx) at (8.5,-1) {$x'\in X$};
\draw[->,teal!65!black] (u) to[bend left=15] (y);
\draw[sarc,teal!65!black] (y)--(z1);
\draw[sarc,teal!65!black] (z1) to[bend left=15] (d);
\draw[sarc,blue!65!black] (d) to[bend right=15] (z2);
\draw[sarc,blue!65!black] (z2)--(xx);
\draw[->,blue!65!black] (xx) to[bend right=15] (v);
\end{tikzpicture}
\caption{The two bypasses in Lemma~\ref{op:sound} according to the
direction of the arc between $d=v_{p+2}$ and $z$. The boxes show
positions in the original arc sequence $P$. The two copies of $z$ denote the same
vertex. Dashed arrows are arcs of $S$.}\label{fig:five}
\end{figure}
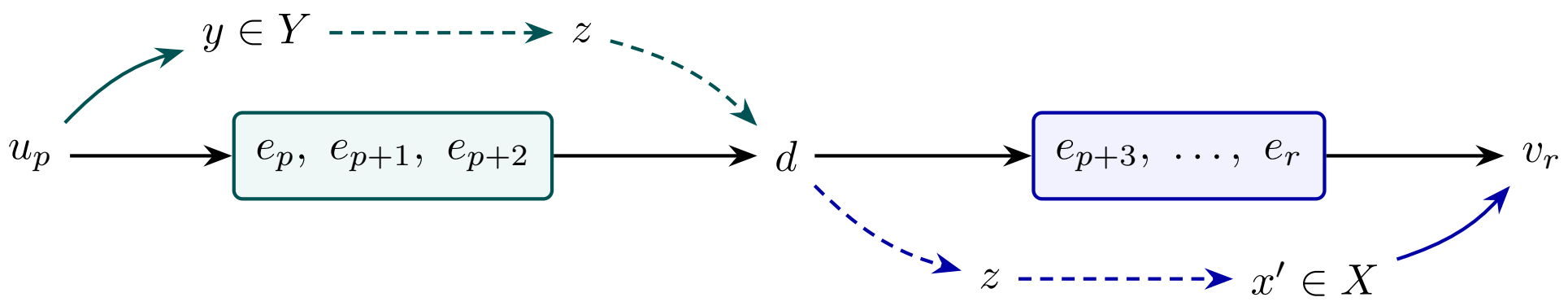

The arc from $H_{\ge i}$ to $H_{\le j}$ excludes \partref{access:none}.
In \partref{access:one}, adjoining the connections
$v_{p-1}\preceq u_p$ and $v_r\preceq u_{r+1}$ to the walk gives
a forbidden bypass. Thus \partref{access:two} gives $u_py,x'v_r$
with $y\in Y$, $x'\in X$. Let $d=v_{p+2}$ in $P$. If $zd\in A(S)$,
then $yzd$ and $d\preceq u_{p+3}$ give $y\prec u_{p+3}$, so $u_py$
bypasses $e_p,\ldots,e_{p+2}$. Otherwise $dz\in A(S)$, so $dzx'$
gives $d\prec x'$ and $x'v_r$ bypasses $e_{p+3},\ldots,e_r$.
In the first case $y\prec u_{p+3}$ gives the positive-length connection required in~\eqref{op:forbid}. In the second, $d\prec x'$ gives that connection. Each bypass replaces at least three consecutive arcs since $r-p\ge5$. Thus in both cases~\eqref{op:forbid} is contradicted (Figure~\ref{fig:five}).

Hence $r-p\le4$. Let $C$ be the set of charged arcs of $P'$ and $R$
the set of distinct arcs of $P$ in positions $p,\ldots,r$. Then
$C\subseteq R$. Since $C$ is a subset of a reduced arc sequence, its arcs have distinct tails and heads. Furthermore, all charged arcs of $P'$ belong to $C$, so $\phi_{P'}(X,Y)=\phi_C(X,Y)$. Applying~\eqref{op:charge} to $C$, monotonicity of $g$ to $C\subseteq R$, and~\eqref{op:window} to $R$ gives
\[
 g(P')=\phi_{P'}(X,Y)=\phi_C(X,Y)\le g(C)\le g(R)\le k.\qedhere
\]
\end{proof}

\begin{theoremproof}{op:result}
By Lemma~\ref{op:sound} the aim is to find the least $k$ for which some arc sequence satisfies the three conditions. Since $g(P)\ge0$ and $k_*\ge b-a+1$, $k\ge\max\{0,b-a+1\}$. The union of in- and out-branchings rooted at one vertex gives $\tau(D)\le2n-2$, so $k_*\le2b-2$. Every nonempty reduced arc sequence has at most $b$ arcs, hence $1\le\ell\le b$.
Fix $k,\ell$.

\smallskip\noindent\textbf{Order of the ends.}
In a reduced arc sequence both sequences
\[
 \lambda(u_1),\ldots,\lambda(u_\ell),\lambda(t)
 \qquad\text{and}\qquad
 \lambda(s),\lambda(v_1),\ldots,\lambda(v_\ell)
\]
are nonincreasing, with equality possible only in pure layers.
Indeed, either $u_h\prec u_{h+1}$ or $v_{h-1}\prec v_h$ would give
$v_{h-1}\preceq u_{h+1}$ by \eqref{eq:links}, allowing deletion of
$e_h$. Likewise $\lambda(u_h)<\lambda(v_h)$ would allow deletion
of $e_h$, and $\lambda(v_h)<\lambda(u_{h+2})$ would allow deletion
of $e_{h+1}$. Since $v_h\preceq u_{h+1}$, the following order of the
ends has nonincreasing layer indices.
\begin{equation}\label{eq:ends}
 u_1,\quad (u_{h+1},v_h)_{h=1}^{\ell-1},\quad v_\ell .
\end{equation}

Starting in layer $m$, either choose the next end in \eqref{eq:ends}
in the current layer or pass to the preceding layer. Require the two
orders above, including the comparisons with $s,t$, and allow at most
one tail and one head per mixed layer. Check $u_hv_h\in A(D[H])$ and
\eqref{eq:links} as soon as both ends are known. These restrictions
retain every reduced arc sequence. At most two tails await their heads.

\smallskip\noindent\textbf{Three and five consecutive arcs.}
For lists in these orders it suffices to test \eqref{op:forbid} on
three consecutive arcs. Suppose that $ww'$ is a forbidden bypass
of $e_p,\ldots,e_r$, where $r-p\ge2$. If $v_{p-1}\prec w$, then
$\lambda(v_{r-3})\le\lambda(v_{p-1})$ gives $v_{r-3}\prec w$ by
\eqref{op:order}. Thus $ww'$ bypasses the last three arcs with the
same final connection. If $w'\prec u_{r+1}$, then
$\lambda(u_{p+3})\ge\lambda(u_{r+1})$ gives $w'\prec u_{p+3}$, so
$ww'$ bypasses the first three arcs with the same initial connection.

When choosing $v_r$ with $r\ge3$ we know $v_{r-3}$ and $u_{r+1}$,
using $v_0=s$ and $u_{\ell+1}=t$ at the ends. This pair determines
the test for the last three arcs. For \eqref{op:window} it suffices
to test the last $\min\{5,r\}$ arcs since $g$ is nondecreasing under
inclusion. Hence we need only the four preceding arcs and the tails
awaiting heads.

\smallskip\noindent\textbf{Pairs of layers.}
For each $i$ with $H_i\ne\varnothing$ let
\[
 \eta_i=\max\{j:0\le j\le i,\ H_{\ge i}\nrightarrow H_{\le j}\},
 \qquad c_i=\min\{i,\eta_i+2\}.
\]
For every $i$ with $H_i\ne\varnothing$, the indices $j$ at which $\alpha_i$ must be tested in~\eqref{op:interval} are precisely those with $\beta_j$ defined and $j\le\eta_i$, since $H_{\le j}$ increases with $j$. Instead of retaining $\alpha_i$ from layer $i$
down to $\eta_i$, we compute it on completing layer $c_i$. We show
that the last four chosen tails then suffice.

Suppose that at least four chosen tails have layer index less than $i$ when layer $c_i$ is completed. Since the ends are chosen in nonincreasing layer order, $c_i<i$. By maximality of $\eta_i$ there is an arc $ww'$
of $D[H]$ with $\lambda(w)\ge i$ and $\lambda(w')\le\eta_i+1<c_i$.
The last four chosen tails $u_p,\ldots,u_{p+3}$ have layer indices between $c_i$ and $i-1$. Since $\lambda(w)\ge i>\lambda(u_p)$ and $\lambda(w')<c_i\le\lambda(u_{p+3})$,~\eqref{op:order} gives, in any completion of this partial choice,
\[
 v_{p-1}\preceq u_p\prec w,\qquad w'\prec u_{p+3}.
\]
This gives a forbidden bypass of $e_p,e_{p+1},e_{p+2}$, so we
discard the partial choice even if $v_{p+2}$ is still unknown.

Otherwise, of the $t_0$ tails already chosen let $d\le3$ have index
less than $i$. We have $\sum_{h\ge i}p_h=t_0-d$. If layer $i$ is
mixed, only the $(d+1)$-st most recent tail, if present, can lie in
$H_i$. The deletion in layer $i$ is therefore determined by the stored tails. This gives $\nu_i^+$ when layer $i$ is mixed; when layer $i$ is pure, $\nu_i^+=0$.
Similarly, on completing layer $j$ with $q$ heads chosen so far,
$\sum_{h\le j}r_h=\ell-q+r_j$. In a mixed layer only the most recent
head can lie in $H_j$, determining $\nu_j^-$. For a pure layer
we need only the count $r_j$.

To test \eqref{op:interval} retain two maxima $z_0,z_1$, initially
$0,-\infty$, where $0$ represents $\alpha_{m+1}$. On completing
layer $j$ let $z_2=-\infty$ and, for each $i$ with $c_i=j$, include
$\alpha_i$ in the maximum $z_{j-\eta_i}$. The index is at most two.
If $\beta_j$ is defined, require $\ell+z_0+\beta_j\le k$. For the
next layer retain only $(\max\{z_0,z_1\},z_2)$ and start its head count
at zero. Indeed, at the test for $j$, $z_0$ is the maximum of $0$
and all $\alpha_i$ with $\eta_i\ge j$. The other two maxima contain
the computed values with $\eta_i=j-1,j-2$, respectively. Passing to $j-1$
makes the values for $j-1$ available and leaves those for $j-2$
one layer away. This proves the assertion by induction. Pass through layers disjoint
from $H$ as well, and make the last test with $\beta_0=0$.

\smallskip\noindent\textbf{Correctness and running time.}
A state consists of the layer and position in \eqref{eq:ends}, the
last four completed arcs, at most two tails awaiting heads, the
current head count and the two retained maxima. The position determines
the total numbers of tails and heads chosen. The recorded vertices
include the last four tails and the last head whenever these exist.
Hence each test and the next state depend only on the state and the
next choice. Since repetitions are allowed, partial choices in the
same state have identical continuations. Each step chooses one end
or completes one layer. Accept only if all $2\ell$ ends have been chosen and the test at $j=0$ succeeds after all layers have been considered. Retaining one predecessor per state recovers an arc sequence. Lemma~\ref{op:sound} guarantees success for $k=k_*$ and
excludes success for $k<k_*$. Reduce an arc sequence found for the least
successful $k$ by Observation~\ref{obs:delete} and apply
Lemma~\ref{op:hall} to find the matching.

We count operations on words of $O(\log n)$ bits. The four arcs
and two tails specify at most ten vertices. The two indices, the
count $r_j$ and the two maxima each have $O(n)$ possible values,
since $\ell\le b$ and the layer sums have absolute value $O(n)$. Thus there are $O(n^{15})$ states for fixed $k,\ell$. Before
considering these parameters, compute $g(R)$ for all $O(n^{10})$
sets of at most five arcs in $O(n^{13})$ time by Lemma~\ref{op:hall}.
For each pair of ends record whether any $ww'$ satisfies the bypass
conditions including \eqref{op:forbid}. Compute
the layer sums of $a_h,b_h$, the indices $\eta_i,c_i$ and the mixed
layer matching numbers with no deletion or one specified vertex
deleted. These last computations take $O(n^4)$ time in total. With tables indexed
by the indicated tuples, each of at most $n$ choices of the next
end takes constant time. Completing a layer takes $O(n)$ time for
all $i$ with $c_i=j$. Thus $O(n^{15})$ states take $O(n^{16})$
time for each of $O(n^2)$ pairs $k,\ell$, giving $O(n^{18})$ time
in total.
\end{theoremproof}
\subsection{Proof of Theorem~\ref{main}}\label{sec:end}

\begin{theoremproof}{main}
If $a\le1$, $D$ is strong and semicomplete, so a Hamilton cycle attains all three minima and can be found by Theorem~\ref{thm:hc}. Hence assume $a\ge2$. By~\eqref{eq:matchingfinal}, $\tau(D)=n+\rho(D)$. Every strong spanning subdigraph is an admissible cover, so $\sigma(D)\ge\tau(D)$.

By Theorem~\ref{op:result}, there is a reduced arc sequence $P$ attaining the maximum in~\eqref{eq:matchingfinal}, together with a matching of size $\nu_P$ after deleting the prescribed rows and columns. Together these arcs form an admissible path-cycle factor with $n-|P|-\nu_P=\rho(D)$ paths. Lemma~\ref{op:hall} gives an admissible cover with $2n-|P|-\nu_P=\tau(D)$ arcs. By Proposition~\ref{prop:outside}, this cover yields a strong spanning subdigraph with at most $\tau(D)$ arcs, proving $\sigma(D)\le\tau(D)$. The running times of Theorem~\ref{op:result}, Lemma~\ref{op:hall} and Proposition~\ref{prop:outside} give the stated $O(n^{18})$ bound.
\end{theoremproof}

\section{Concluding remarks}\label{sec:remarks}

The admissibility condition on the factor cannot be omitted.

\begin{example}\label{ex:condition}
Let $I=\{s,t\}$, $H=\{x,y\}$ and
$A(D)=\{sx,xs,ty,yt,sy,xt,yx\}$. The cycles $sxs$ and $tyt$ form a
cycle factor. Since $|I|=|H|$ and $I$ is independent, every cycle
factor alternates between the two parts and omits $yx$. Every
$(t,s)$-path in $D$ uses $yx$, so no cycle factor is admissible.
The path $tyxs$ is admissible since $sxt$ lies in $S$. Thus
$\rho(D)=1$. Adding $sx,yt$ to $tyxs$ gives a minimum admissible
cover. Replacing $sx$ by $sy$ gives the two cycles $syxs$ and $tyt$ meeting at $y$. Thus
$\sigma(D)=5$.
\end{example}

A cycle of order $c$ gives $\sigma(D)\le 2n-c$. Contract the cycle
to a vertex, take spanning in- and out-trees rooted there and lift
their arcs. Together with the cycle they use at most $2(n-c)+c$ arcs.
Even for a longest cycle the gap $2n-c-\sigma(D)$ can be arbitrarily large.

\begin{example}\label{ex:parallel}
For integers $m,t\ge2$ take disjoint sets in the following order.
\[
 \{p\},\ A_1,\ B_1,\ \ldots,\ A_{m-1},\ B_{m-1},\ A_m,\ \{q\}.
\]
Each $A_i$ and each $B_i$ has $t$ vertices. Let $I=\bigcup_{i=1}^m A_i$
be independent, let $H$ consist of all other vertices and let each
$B_i$ induce a transitive tournament. For vertices in distinct sets
with at least one in $H$, take precisely the forward arc, except
that the only arc between $p$ and $q$ is $qp$.

Take $t$ internally disjoint $(p,q)$-paths, each using one vertex of
every intermediate set in order. Together with $qp$ they form a
strong spanning subdigraph with $2mt+1$ arcs. Every strong spanning
subdigraph needs at least $2mt$ arcs incident with $I$ and also
$qp$, the only arc leaving $q$. Hence $\sigma(D)=2mt+1$.
Keep one path with $qp$ as a cycle and delete $p,q$ from the other
paths. This gives an admissible factor with $t-1$ paths, since all
deleted arcs belong to $S$.

Since $D-qp$ is acyclic, every cycle uses $qp$. The remaining
$(p,q)$-path meets each independent set $A_i$ at most once.
Conversely, one can use all vertices of $H$ in order, traversing each
$B_i$ in its transitive order, and one vertex of each $A_i$.
Thus $c=2+(m-1)t+m$ for a longest cycle. Since $n=2+(2m-1)t$,
we have $2n-c-\sigma(D)=(m-1)(t-1)$.
\end{example}

\end{document}